\documentclass[10pt,english,letterpaper,reqno]{amsart}

\title[Perverse Sheaves and Pure Inner Forms]{Perverse Sheaves on Vogan Varieties Decompose According to Pure Inner Forms}

\author[J. Steele]{James Steele}
\address{Department of Mathematics and Statistics, University of Calgary, 
2500 University Drive NW, 
Calgary, Alberta, 
T2N 1N4, 
Canada}
\email{james.steele@ucalgary.ca}

\usepackage[T1]{fontenc}

\usepackage{amssymb,url,xspace,amsthm,adjustbox}%, stix}
\usepackage[alphabetic,nobysame]{amsrefs}
\usepackage{mathtools}
\usepackage{graphicx}

\newcommand{\ZZ}{{\mathbb{Z}}}

\newcommand{\CC}{{\mathbb{C}}}

\DeclareMathOperator{\GL}{GL}

\DeclareMathOperator{\SL}{SL}

\newcommand{\dualgroup}[1]{{\widehat{#1}}}

\DeclareMathOperator{\id}{id}
\DeclareMathOperator{\Ext}{Ext}

\DeclareMathOperator{\End}{End}

\newcommand{\abs}[1]{{\vert #1 \vert}}
\newcommand{\ceq}{{\, :=\, }}

\newcommand{\Perv}{\mathbf{Per}}

\newcommand{\Rep}{\mathbf{Rep}}

\newcommand{\IC}{\text{IC}}

\makeatletter
\newcommand{\labitem}[2]{
\def\@itemlabel{\textbf{#1}}
\item
\def\@currentlabel{#1}\label{#2}}
\makeatother
\newcommand{\Hom}{\mathrm{Hom}}

\newcommand{\bpm}{\begin{pmatrix}}
\newcommand{\epm}{\end{pmatrix}}

\newcommand{\bspm}{\left(\begin{smallmatrix}}
\newcommand{\espm}{\end{smallmatrix}\right)}
\newcommand{\Mod}{{\operatorname{\mathbf{Mod}}}}

\renewcommand{\IC}{\mathcal{I\hskip-1pt C}}

\renewcommand{\Rep}{\operatorname{\mathbf{Rep}}}

\newcommand{\For}{\operatorname{For}}

\usepackage{float}
\usepackage{quiver}

\usepackage{datetime}
\usepackage[T1]{fontenc}
\usepackage[indent]{parskip}

\usepackage{amssymb}
\usepackage{mathrsfs,stmaryrd}
\usepackage{yfonts, bbm}
\usepackage{enumitem}
\usepackage{hyperref}
\hypersetup{
  colorlinks   = true, %Colours links instead of ugly boxes
  urlcolor     = blue, %Colour for external hyperlinks
  linkcolor    = blue, %Colour of internal links
  citecolor   = magenta %Colour of citations
}

\usepackage{tikz}
\usetikzlibrary{shapes,arrows,calc,matrix}
\usepackage{tikz-cd}
\usepackage{todonotes}
\usepackage{color}

\usepackage{amsmath}
\usepackage{lipsum}
\usepackage{setspace}

\theoremstyle{definition}
  
\newtheorem{theorem}{Theorem}[section]
\newtheorem{corollary}[theorem]{Corollary}
\newtheorem{lemma}[theorem]{Lemma}
\newtheorem{proposition}[theorem]{Proposition}

\date{\today}     
\begin{document}

%\dedicatory{}

\begin{abstract}
In Vogan's geometric formulation of the local Langlands correspondence for a $p$-adic group $G(F)$, local systems on the $\dualgroup{G}$-orbits of varieties of Langlands parameters are associated with the pure inner forms for $G$ according to the Kottwitz isomorphism. In this article, we produce a geometric characterization of the pure inner form associated with a given perverse sheaf, and demonstrate that the category of $\dualgroup{G}$-equivariant perverse sheaves admits an orthogonal decomposition according to this association. 
\end{abstract}
 
\maketitle
\tableofcontents

\setcounter{section}{-1}

\section{Introduction}

In \cite{Vog93}, David Vogan outlines a reinterpretation of the local Langlands correspondence for an algebraic group $G$ over a $p$-adic field $F$ that distinguishes between smooth irreducible representations of $G(F)$ that correspond to a common Langlands parameter $\phi:W_F\times \SL_2(\CC) \to {}^L G$. Explicitly, Vogan produced the moduli space $X_\lambda$ whose points correspond to those Langlands parameters $\phi$ that agree upon pullback to $W_F$, \emph{i.e.}, so that 
\[
\phi\left(w, \operatorname{diag}(\abs{w}_F^{1/2}, \abs{w}_F^{-1/2})\right) = \lambda(w), \quad w \in W_F 
\]
where the resulting map that collects these parameters $\lambda:W_F \to {}^LG$ is called an \emph{infinitesimal parameter}. The space $X_\lambda$ inherits the $\dualgroup{G}$-action on the set of Langlands parameters, so that the orbits $X_\lambda/\dualgroup{G}$ are in bijection with the conjugacy classes of Langlands parameters for $G$ that agree with $\lambda$ upon pullback. For any Langlands parameter $\phi$, distinct isomorphism classes of smooth irreducible representations of $G(F)$ that live in the $L$-packet $\Pi_\phi(G,F)$ thus correspond to distinct isomorphism classes of $\dualgroup{G}$-equivariant local systems that live on the corresponding $\dualgroup{G}$-orbit $C_\phi \subset X_\lambda$ (see \cite{CFMMX}*{Section~4} for a full construction). However, in general, an orbit $C_\phi$ may have more classes of $\dualgroup{G}$-equivariant local systems than there are classes of irreducible representations in $\Pi_\phi(G,F)$, though these additional local systems nonetheless carry representation-theoretic significance. 

A crucial insight that resulted from Vogan's construction is that the local Langlands correspondence should be understood not for representations of $G(F)$ in isolation, but in concert with representations of different \emph{forms} of $G(F)$, \emph{i.e.}, algebraic groups $G'$ that enjoy an isomorphism
\[
G' \times_F \overline{F} \cong G \times_F \overline{F} 
\]
where $\overline{F}$ is any choice of algebraic closure for the field. Indeed, any such form of $G$ produces $\dualgroup{G}$ as its dual, and thus shares the same Langlands parameters as $G$. In the case that $G$ is connected, for any such Langlands parameter $\phi$, Vogan demonstrated that the additional $\dualgroup{G}$-equivariant local systems that appear on $C_\phi$ parametrize smooth irreducible representations of certain forms of $G$ determined by pure inner forms $H^1(F,G)$ \cite{CFMMX}*{Section~3.8}. In short, if we let $\Phi_\lambda(G,F)$ denote the set of $\dualgroup{G}$-conjugacy classes of Langlands parameters, Vogan demonstrated that the Langlands correspondence, at a chosen infinitesimal parameter $\lambda$, can be phrased as a bijection 
\[
\bigsqcup_{(\phi, \delta)} \Pi_\phi(G^\delta, F) \xrightarrow{\sim} \Perv_{\dualgroup{G}}(X_\lambda)^{\text{simp}} 
\]
where $(\phi, \delta)$ ranges over the product $\Phi_\lambda(G,F) \times H^1(F,G)$, the set $\Pi_\phi(G^\delta,F)$ is the $L$-packet at $\phi$ for $G^\delta$, the form of $G$ determined by the pure inner form $\delta \in H^1(F,G)$, and $\Perv_{\dualgroup{G}}(X_\lambda)^{\text{simp}}$ denotes the set of isomorphism classes of simple $\dualgroup{G}$-equivariant perverse sheaves on $X_\lambda$, as any simple perverse sheaf is determined by a simple local system on an orbit. In the case that $G = G^\circ \rtimes A$ is disconnected, for some finite group $A$, recent developments in the Langlands program for disconnected groups (\emph{cf.}, \cite{CHLLRXS26}, \cite{Kal22}) have demonstrated that Vogan's architecture generalizes \emph{mutatis mutandis}. In particular, all of the above results likewise hold in the form stated above, with the sole modification of pure inner forms being indexed by the orbit set $H^1(F,G^\circ)/A$ (for details, see \cite{CHLLRXS26}*{Definition~3.5, Lemma~3.8}). 

The purpose of this article is to demonstrate that the identification of $\dualgroup{G}$-equivariant perverse sheaves on $X_\lambda$ with pure inner forms, in both the connected and disconnected case, is compatible with the categorical structure of the Abelian category $\Perv_{\dualgroup{G}}(X_\lambda)$. Specifically, with Theorem~\ref{thm:disconnectedDecomposition}, we demonstrate that there is a decomposition of Abelian categories
\[
\Perv_{\dualgroup{G}}(X_\lambda) \simeq \bigoplus_{[\delta] \in H^1(F,G^\circ)/A} \Perv_{\dualgroup{G}}(X_\lambda)^{[\delta]}, 
\]
where each $\Perv_{\dualgroup{G}}(X_\lambda)^{[\delta]}$ denotes the summand subcategory of those equivariant perverse sheaves attached to the orbit $[\delta] \in H^1(F,G^\circ)/A$. In particular, if $[\delta], [\delta'] \in H^1(F,G^\circ)/A$ are distinct, so that $[\delta] \cap [\delta'] = \emptyset$, and if $\mathcal{F}_{[\delta]}$ and $\mathcal{F}_{[\delta']}$ denote a pair of $\dualgroup{G}$-equivariant perverse sheaves associated with $[\delta]$ and $[\delta']$, respectively, we have 
\[
\Hom_{\Perv_{\dualgroup{G}}(X_\lambda)} (\mathcal{F}_{[\delta]}, \mathcal{F}_{[\delta']}) = 0 .
\]
This establishes the decomposition conjectured in \cite{CHLLRXS26}*{Remark~10.17} for the case where $A$ is a cyclic group, while extending the construction to the more general setting where $A$ is finite and constant from \cite{Kal22}. To prove this result, we begin by demonstrating the categorical decomposition in the connected case in Section~\ref{sec:connected}, proceeding to lift the results to the disconnected case in Section~\ref{sec:disconnected}. 
\section{Characters, Perverse Sheaves, and Pure Inner Forms}\label{sec:connected} 
Let $G$ be a connected reductive algebraic group and let $F$ be a $p$-adic field, and let $G$ be quasi-split over $F$. Take $\dualgroup{G}$ to be the Langlands dual group of $G$. Denote by $\Phi(G,F)$ the set of Langlands parameters for these choices, taken up to $\dualgroup{G}$-conjugacy, and denote by $\Phi_\lambda(G,F)$ the subset of Langlands parameters collected by an infinitesimal parameter $\lambda$ with $X_\lambda$ the associated Vogan variety. For any Langlands parameter $\phi \in \Phi_\lambda({G},F)$ with infinitesimal parameter $\lambda$, we can describe the \emph{equivariant fundamental group} of the orbit $C_\phi \subset X_\lambda$ upon the choice of basepoint $x_\phi \in C_\phi$, given by 
\[
\pi_1^{\dualgroup{G}}(C_\phi, x_\phi) := \pi_0(Z_{\dualgroup{G}}(x_\phi)) = Z_{\dualgroup{G}}(x_\phi)/Z_{\dualgroup{G}}(x_\phi)^\circ. 
\]
That is, $\pi_1^{\dualgroup{G}}(C_\phi, x_\phi)$ is the component group for the stabilizer of the point $x_\phi$. Since $\dualgroup{G}$ acts transitively on any of its orbits, there is an equivalence of categories 
\[
\rho_\phi: \textbf{Loc}_{\dualgroup{G}}(C_\phi) \xrightarrow{\sim} \textbf{Rep}(\pi_1^{\dualgroup{G}}(C_\phi, x_\phi)) , 
\]
where the latter category is the category of finitely dimensional complex representations of the equivariant fundamental group \cite{CFMMX}*{Section~4.6}. We wish to relate the equivariant fundamental group of each orbit to pure inner forms for $G$. The natural inclusion
\[
Z(\dualgroup{G})^{\Gamma_F} \hookrightarrow Z_{\dualgroup{G}}(x_\phi),
\]
induces a homomorphism between the corresponding component groups
\begin{equation}\label{eqn:inducedMap}
\varphi_\phi: \pi_0(Z({\dualgroup{G}})^{\Gamma_F})  \rightarrow \pi_0(Z_{\dualgroup{G}}(x_\phi)). 
\end{equation}
In general, this group homomorphism is neither injective nor surjective \cite{Vog93}*{Section~4}. Thus, a local system $\mathcal{M} \in \textbf{Loc}_{\dualgroup{G}}(C_\phi)$ is associated with a pure inner form $\delta \in H^1(F,G)$ if and only if there exists an isomorphism 
\[
\varphi_\phi^* \rho_\phi(\mathcal{M}) \cong \kappa(\delta)^{\oplus \mathrm{rk} \mathcal{M}} ,
\]
where $\kappa$ is the \emph{Kottwitz isomorphism}, \cite{Kot86}*{Theorem~1.2}, given by
\begin{equation}\label{eqn:connectedKottwitz}
\kappa: H^1(F,G) \xrightarrow{\sim} \Hom(\pi_0(Z(\dualgroup{G})^{\Gamma_F}) , \CC^*). 
\end{equation}
Since the image of $\varphi_\phi$ is central in $\pi_0(Z_{\dualgroup{G}}(x_\phi))$, Schur's lemma ensures that every irreducible $\dualgroup{G}$-equivariant local system on $C_\phi$ is associated with a unique pure inner form. As we shall see throughout the remainder of this section, this characterization may also be achieved geometrically, by adapting the theory of central characters for perverse sheaves. To this end, we use the techniques from \cite{RR16}*{Appendix~A} for central characters of perverse sheaves. 

The central subgroup $Z(\dualgroup{G})^{\Gamma_F}$ acts trivially on $X_\lambda$ through the $\dualgroup{G}$-action, and we let $\alpha$ denote the induced action on the corresponding quotient: 
\begin{equation}\label{eqn:actionFactorization}\begin{tikzcd}[ampersand replacement=\&]
	{\dualgroup{G}\times X_\lambda} \&\& {\dualgroup{G}/Z(\dualgroup{G})^{\Gamma_F} \times X_\lambda} \\
	\&\& {X_\lambda}
	\arrow["{q \times 1}", from=1-1, to=1-3]
	\arrow["{\text{Ad}}"', from=1-1, to=2-3]
	\arrow["\alpha", from=1-3, to=2-3]
\end{tikzcd}\end{equation}
Taking the $\dualgroup{G}$-equivariant local systems on this quotient allows for a geometric characterization of the characters of $\pi_0(Z(\dualgroup{G})^{\Gamma_F})$, which correspond to pure inner forms via the Kottwitz isomorphism.
\begin{lemma}\label{lemma:smallEquivalence}
    There is an equivalence of categories 
    \[
\Rep(\pi_0(Z(\dualgroup{G})^{\Gamma_F}) ) \xrightarrow{\sim} \mathbf{Loc}_{\dualgroup{G}}(\dualgroup{G}/Z(\dualgroup{G})^{\Gamma_F}); \quad \chi \mapsto \mathcal{L}_\chi
    \]
where $\dualgroup{G}$ acts on $\dualgroup{G}/Z(\dualgroup{G})^{\Gamma_F}$ via left translation. 
\begin{proof}
The left translation action is transitive on the quotient space of any central subgroup. In particular, $\dualgroup{G}/Z(\dualgroup{G})^{\Gamma_F}$ has a unique $\dualgroup{G}$-orbit, and the category $\Perv_{\dualgroup{G}}(\dualgroup{G}/Z(\dualgroup{G})^{\Gamma_F})$ is equivalent, up to shift, to the category of $\dualgroup{G}$-equivariant local systems. Therefore, similarly to \cite{RR16}*{Proposition~A.1}, equivariant induction gives the equivalence
\[
\textbf{Loc}_{\dualgroup{G}}(\dualgroup{G}/Z(\dualgroup{G})^{\Gamma_F}) \simeq \textbf{Loc}_{Z(\dualgroup{G})^{\Gamma_F}}(\text{pt}), 
\]
with $Z(\dualgroup{G})^{\Gamma_F}$ acting trivially. The entire group, thus, stabilizes this point and \cite{Achar}*{Proposition~6.2.13} implies the stated result. 
\end{proof}
\end{lemma}
The Kottwitz isomorphism $\kappa$, described in Equation~\ref{eqn:connectedKottwitz} above, associates pure inner forms with characters of $\pi_0(Z(\dualgroup{G})^{\Gamma_F})$. Given the above result, these characters, in turn, have a geometric interpretation as $\dualgroup{G}$-equivariant local systems on the quotient $\dualgroup{G}/Z(\dualgroup{G})^{\Gamma_F}$. By definition, a simple perverse sheaf $\mathcal{F} \cong \IC(\mathcal{M})$ is attached to a pure inner form $\delta \in H^1(F,G)$ if and only if the monodromy representation corresponding to $\mathcal{M}$ is isomorphic to $\kappa(\delta)^{\oplus n}$, for some $n \in \ZZ_{>0}$, after pullback along $\varphi_\phi$, the induced map from Equation~\ref{eqn:inducedMap}. We now demonstrate that this characterization can be phrased completely geometrically, arguing similarly to \cite{RR16}*{Lemma~A.3}. 
\begin{lemma}\label{lem:localPullback}
    Let $C_\phi \subset X_\lambda$ be a $\dualgroup{G}$-orbit and $\mathcal{M}$ be an irreducible $\dualgroup{G}$-equivariant local system attached to a pure inner form $\delta \in H^1(F,G)$. Then, 
\[
\alpha_\phi^*\mathcal{M} \cong \mathcal{L}_{\kappa(\delta)} \boxtimes \mathcal{M}  
\]
where $\alpha_\phi: \dualgroup{G}/Z(\dualgroup{G})^{\Gamma_F} \times C_\phi \to C_\phi$ is the action map from Diagram~\ref{eqn:actionFactorization} restricted to the orbit $C_\phi$. 
\end{lemma}
\begin{proof}
Fix a base point $x_\phi \in C_\phi$ and take $\mathcal{M}$ to be a $\dualgroup{G}$-equivariant local system on $C_\phi$ whose corresponding monodromy representation
\[
\mu: \pi_0(Z_{\dualgroup{G}}(x_\phi)) \longrightarrow \GL(\mathcal{M}_{x_\phi}) 
\]
satisfies $\varphi_\phi^* \mu \cong \kappa(\delta)^{\oplus \mathrm{rk} \mathcal{M}}$. Taking the stalk of this local system, after pullback along $\alpha_\phi$, we get
\[
\left(\alpha_\phi^* \mathcal{M}\right)_{([1],x_\phi)} \cong \mathcal{M}_{\alpha([1],x_\phi)} = \mathcal{M}_{x_\phi}.  
\]
Thus, pullback along $\alpha_\phi$ preserves the rank of any local system. Composing $\alpha_\phi$ with the map $C_\phi \to \dualgroup{G}/Z(\dualgroup{G})^{\Gamma_F}\times C_\phi$ given by $x \mapsto ([1], x)$ gives the identity map on $C_\phi$, and so pulling back  $\alpha_\phi^* \mathcal{M}$ along this map recovers $\mathcal{M}$ itself. Since $\dualgroup{G}$ is connected, $\mathcal{M}$ remains irreducible after forgetting the $\dualgroup{G}$-action, and thus, so does $\alpha_\phi^* \mathcal{M}$, as $\alpha_\phi$ admits a section and thus induces a surjection on the level of fundamental groups. By \cite{Lyu01}*{Theorem~5.1}, there is an equivalence of categories 
\[
\textbf{Loc}(\dualgroup{G}/Z(\dualgroup{G})^{\Gamma_F} \times C_\phi) \simeq \textbf{Loc}(\dualgroup{G}/Z(\dualgroup{G})^{\Gamma_F}) \boxtimes \textbf{Loc}( C_\phi),
\]
and thus irreducible local systems on the product correspond precisely to pure tensors of irreducible local systems on each factor. It follows that
\[
\alpha_\phi^*(\mathcal{M}) \cong \mathcal{L}_\chi \boxtimes \mathcal{M},
\]
where $\mathcal{L}_\chi $ is the irreducible local system corresponding to some character $\chi:\pi_0(Z(\dualgroup{G})^{\Gamma_F}) \to \CC^\times$. What is left to show is, therefore, that there exists an isomorphism $\chi \cong \kappa(\delta)$. 

To isolate the rank-one local system $\mathcal{L}_\chi$, we consider the restriction of $\alpha_\phi$ to this point:
\[
\alpha_\phi(-, x_\phi): \dualgroup{G}/Z(\dualgroup{G})^{\Gamma_F} \to C_\phi; \qquad [g] \mapsto \alpha_\phi([g],x_\phi).
\]
Then $\alpha_\phi(-, x_\phi)^*\mathcal{M} \cong \mathcal{L}_\chi^{\oplus \mathrm{rk} \mathcal{M}}$. Since the action map factors through the quotient by $Z(\dualgroup{G})^{\Gamma_F}$, this map is well-defined, and we get the commuting diagram
\[
\begin{tikzcd}[row sep=1em]
    {Z(\dualgroup{G})^{\Gamma_F}}
    && {\widehat G}
    && {\widehat G/Z(\dualgroup{G})^{\Gamma_F}} \\
    \\
    {Z_{\widehat G}(x_\phi)}
    && {\widehat G}
    && {C_\phi}
    \arrow[tail, from=1-1, to=3-1]
    \arrow[tail, from=1-1, to=1-3]
    \arrow[tail, from=3-1, to=3-3]
    \arrow["{\mathrm{id}}", from=1-3, to=3-3]
    \arrow[from=1-3, to=1-5]
    \arrow["{g\mapsto g\cdot x_\phi}"', from=3-3, to=3-5]
    \arrow["{\alpha_\phi(-,x_\phi)}", from=1-5, to=3-5]
\end{tikzcd}
\]
Passing to the homotopy exact sequences, we get the commuting diagram of groups 
\[
\begin{tikzcd}[row sep=1em]
    {\pi_1(\widehat G/Z(\dualgroup{G})^{\Gamma_F},[1])}
    && {\pi_1(C_\phi,x_\phi)} \\
    \\
    {\pi_0(Z(\dualgroup{G})^{\Gamma_F})}
    && {\pi_0(Z_{\widehat G}(x_\phi))}
    \arrow["{\pi_1(\alpha_\phi(-,x_\phi))}", from=1-1, to=1-3]
    \arrow["{\partial_{Z(\dualgroup{G})^{\Gamma_F}}}"', from=1-1, to=3-1]
    \arrow["{\partial_\phi}", from=1-3, to=3-3]
    \arrow["{\varphi_\phi}"', from=3-1, to=3-3]
\end{tikzcd}
\]
This implies that pullback of representations along $\varphi_\phi$ lifts to pullback of monodromy representations along $\pi_1(\alpha_\phi(-,x_\phi))$. Equivalently, the diagram 
\begin{equation}\label{eqn:localDiagram}
\begin{tikzcd}[row sep=1em]
    {\mathbf{Loc}_{\widehat G}(C_\phi)}
    && {\mathbf{Loc}_{\widehat G}(\widehat G/Z(\dualgroup{G})^{\Gamma_F})} \\
    \\
    {\Rep(\pi_0(Z_{\widehat G}(x_\phi)))}
    && {\Rep(\pi_0(Z(\dualgroup{G})^{\Gamma_F}))}
    \arrow["{\alpha_\phi(-,x_\phi)^*}", from=1-1, to=1-3]
    \arrow["{\rho_\phi}"', from=1-1, to=3-1]
    \arrow["\rho^{-1}"', from=3-3, to=1-3]
    \arrow["{\varphi_\phi^*}"', from=3-1, to=3-3]
\end{tikzcd}
\end{equation}
commutes, where $\rho$ and $\rho_\phi$ denote the respective equivalences of categories of equivariant local systems and representations of the equivariant fundamental group. Specifically, for the choice of local system $\mathcal{M}$ with corresponding monodromy representation $\mu$, we have
\[
\rho^{-1}(\varphi_\phi^*(\rho_\phi(\mathcal{M}))) = \rho^{-1}(\varphi_\phi^*\mu ) =  \rho^{-1}\left(\kappa(\delta)^{\oplus \mathrm{rk} \mathcal{M} }\right) = \mathcal{L}_{\kappa(\delta)}^{\oplus \mathrm{rk} \mathcal{M}}, 
\]
providing the desired identification. 
\end{proof}
Since any simple equivariant perverse sheaf is isomorphic to the intermediate extension of suitably shifted irreducible equivariant local systems, we may lift this geometric characterization of pure inner forms to the simple objects of $\Perv_{\dualgroup{G}}(X_\lambda)$. To demonstrate this decomposition, we adapt the approach taken in \cite{AHJR17}*{Appendix~A} for perverse sheaves on the nilcone. 
\begin{proposition}\label{prop:Pullback}
    Using the construction stated in Diagram~\ref{eqn:actionFactorization}, a simple perverse sheaf $\mathcal{F} \in \Perv_{\dualgroup{G}}(X_\lambda)$ is attached to a pure inner form $\delta \in H^1(F,G)$ if and only if there is an isomorphism 
    \[
\alpha^*(\mathcal{F}) \cong \mathcal{L}_{\kappa(\delta)} \boxtimes \mathcal{F}.
    \]
\end{proposition}
\begin{proof}
Since $\mathcal{F}$ is simple, we have $\mathcal{F} \cong j^\phi_{!*}(\mathcal{M}[d_\phi])$ for some $L$-parameter $\phi$ and local system $\mathcal{M} \in \textbf{Loc}_{\dualgroup{G}}(C_\phi)$, where $j^\phi:C_\phi \hookrightarrow X_\lambda$ denotes the embedding of the orbit. Assume that $\delta \in H^1(F,G)$ is the pure inner form corresponding to $\mathcal{M}$. Then, by definition, 
\[
\kappa(\delta) \cong \varphi_\phi^* \rho_\phi(\mathcal{M}) .
\]
Arguing similarly to \cite{RR16}*{Lemma~A.3}, consider the natural map $j^\phi_! \mathcal{M}[d_\phi] \to j^\phi_* \mathcal{M}[d_\phi]$, where $d_\phi := \dim~C_\phi$, and consider the Cartesian square
\[\begin{tikzcd}[ampersand replacement=\&]
	{\dualgroup{G}/Z(\dualgroup{G})^{\Gamma_F} \times C_\phi} \&\& {C_\phi} \\
	{\dualgroup{G}/Z(\dualgroup{G})^{\Gamma_F} \times X_\lambda} \&\& {X_\lambda}
	\arrow["{\alpha_\phi}", from=1-1, to=1-3]
	\arrow["{1 \times j^\phi}", tail, from=1-1, to=2-1]
	\arrow["{j^\phi}", tail, from=1-3, to=2-3]
	\arrow["\alpha", from=2-1, to=2-3]
\end{tikzcd}\]
By base-change for Cartesian diagrams, pullback along $\alpha$ commutes with taking intermediate extension, as the action map $\alpha$ is smooth of relative dimension $d = \dim(\dualgroup{G}/Z(\dualgroup{G})^{\Gamma_F})$. That is, the pullback of $\mathcal{F}$ along both directions in the above diagram agrees, up to isomorphism. Hence, using Lemma~\ref{lem:localPullback}, we calculate
\begin{align*}
\alpha^* \mathcal{F} & \cong \alpha^*(j_{!*}^\phi \mathcal{M}[d_\phi]) \\
& \cong (1 \times j^\phi)_{!*}(\alpha_\phi^* \mathcal{M}[d_\phi]) \\
& \cong (1 \times j^\phi)_{!*} (\mathcal{L}_{\kappa(\delta)} \boxtimes \mathcal{M}[d_\phi]) \\
& \cong \mathcal{L}_{\kappa(\delta)} \boxtimes j^\phi_{!*}\mathcal{M}[d_\phi] \\
& \cong \mathcal{L}_{\kappa(\delta)} \boxtimes \mathcal{F}.   
\end{align*}
On the other hand, suppose that $\alpha^* \mathcal{F} \cong \mathcal{L}_{\kappa(\delta)} \boxtimes \mathcal{F}$. Since $\mathcal{F} = \IC(\mathcal{M})$, if $\mathcal{M}$ has monodromy representation
\[
\mu:\pi_0(Z_{\dualgroup{G}}(x_\phi)) \to \GL(\mathcal{M}_{x_\phi}), 
\]
we must show that the restriction of $\mu$ under the inclusion $Z(\dualgroup{G})^{\Gamma_F} \hookrightarrow Z_{\dualgroup{G}}(x_\phi)$ lies in the essential image of $\kappa(\delta)^{\oplus n}$, for some $n \in \ZZ_{>0}$. Restricting the action at $x_\phi \in C_\phi$ to produce the map $\alpha_\phi(-,x_\phi):\dualgroup{G}/Z(\dualgroup{G})^{\Gamma_F} \to C_\phi$, we have 
\[
\alpha(-,x_\phi)^* \mathcal{M} \cong \mathcal{L}_{\kappa(\delta)}^{\oplus \mathrm{rk} \mathcal{M}}.
\]
Using the maps in the commuting diagram in Equation~\ref{eqn:localDiagram} at the end of the proof of Lemma~\ref{lem:localPullback}, the pullback of $\mu$, the monodromy representation for $\mathcal{M}$, gives
\begin{align*}
\varphi_\phi^*(\mu) & = \rho(\alpha_\phi(-,x_\phi)^*(\rho_\phi^{-1}(\mu))) \\
& = \rho(\alpha_\phi(-,x_\phi)^*(\mathcal{M})) \\
& \cong \rho(\mathcal{L}_{\kappa(\delta)}^{\oplus \mathrm{rk} \mathcal{M}}) \\
& = \kappa(\delta)^{\oplus \mathrm{rk}\mathcal{M}} .
\end{align*}
Thus, the stated equivalent characterization of pure inner forms attached to simple $\dualgroup{G}$-equivariant perverse sheaves on $X_\lambda$ holds.
\end{proof}
Given this geometric characterization of the simple $\dualgroup{G}$-equivariant perverse sheaves on $X_\lambda$ attached to a pure inner form $\delta \in H^1(F,G)$, we are now able to produce a decomposition of the full category $\Perv_{\dualgroup{G}}(X_\lambda)$ into orthogonal summands, each indexed by the elements of $H^1(F,G)$. Each such $\delta \in H^1(F,G)$ will correspond to a summand subcategory $\Perv_{\dualgroup{G}}(X_\lambda)^\delta$, consisting of the full subcategory whose simple constituents are associated with $\delta$. That is to say, a simple object $\IC(\mathcal{M})$ lies in $\Perv_{\dualgroup{G}}(X_\lambda)^\delta$ if and only if $\alpha^*\IC(\mathcal{M}) \cong \mathcal{L}_{\kappa(\delta)} \boxtimes \IC(\mathcal{M})$. 
\begin{theorem}\label{thm:connectedDecomposition}
    In the case that $G$ is connected, there is a decomposition of the Abelian category $\Perv_{\dualgroup{G}}(X_\lambda)$ according to pure inner forms 
    \[
\Perv_{\dualgroup{G}}(X_\lambda) = \bigoplus_{\delta \in H^1(F,G)} \Perv_{\dualgroup{G}}(X_\lambda)^\delta,
    \]
    for any infinitesimal parameter $\lambda:W_F \to {}^L G$. 
\end{theorem}
\begin{proof}
Take $\mathcal{F}$ and $\mathcal{G}$ to be $\dualgroup{G}$-equivariant perverse sheaves on $X_\lambda$, where 
\[
\alpha^*\mathcal{F} \cong \mathcal{L}_\chi \boxtimes \mathcal{F} , \qquad \alpha^*\mathcal{G} \cong \mathcal{L}_{\chi'} \boxtimes \mathcal{G} ,
\]
$\chi \not\cong \chi'$ and $\alpha$ is the action map defined in the diagram from Equation~\ref{eqn:actionFactorization}. 
Since $Z(\dualgroup{G})^{\Gamma_F}$ is a closed subgroup acting trivially on $X_\lambda$, it follows from \cite{AHJR17}*{Lemma~A.1} that 
\[
\Hom_{D^b_{\dualgroup{G}}(X_\lambda)}(\mathcal{F}, \mathcal{G}[1]) \cong \Ext_{\Perv_{\dualgroup{G}}(X_\lambda)}^1(\mathcal{F}, \mathcal{G}) = 0.
\]
Together, these results imply that $\Perv_{\dualgroup{G}}(X_\lambda)$ decomposes into summand subcategories according to the character group $\Hom(\pi_0(Z(\dualgroup{G})^{\Gamma_F}), \CC^\times),$ since $\Perv_{\dualgroup{G}}(X_\lambda)$ is equivalent to the category of finite-dimensional modules over a finite-dimensional algebra \cite{Vil94}*{Theorem~4.3}, and the indecomposable summands of any such category are indexed by the connected components of the Ext-quiver for the category (\emph{cf.}, \cite{ASS}*{Chapter~2}). That this decomposition may be indexed by pure inner forms is then a consequence of the Kottwitz isomorphism, described in Equation~\ref{eqn:connectedKottwitz}.
\end{proof}
This decomposition allows for a more precise characterization of the \emph{principal block} from \cite{CS24}*{Definition~2.2}. This notion was meant to capture those simple $\dualgroup{G}$-equivariant perverse sheaves on $X_\lambda$ attached to the quasi-split form of $G$. By \cite{Vog93}*{Section~2}, the principal block is then precisely $\Perv_{\dualgroup{G}}(X_\lambda)^{[1]}$, for the identity cocycle class $[1] \in H^1(F,G)$, as viewed through the lens of this decomposition. 

\section{Decomposition for Disconnected Groups}\label{sec:disconnected}
Assume now that $G = G^\circ \rtimes A$ where $G^\circ$ is a connected quasi-split reductive group over $F$ and $A$ is a finite group whose action on $G^\circ$ is compatible with $F$, in the sense of \cite{Kal22}*{Section~3.2}. Then, following \cite{Kal22}*{Section~4.5}, this action induces a corresponding action on $\dualgroup{G}^\circ$, the Langlands dual group of the connected component, and we define the \emph{dual group} of $G$ to be 
\[
\dualgroup{G} \ceq \dualgroup{G}^\circ \rtimes A, 
\]
where the semidirect product structure is defined according to the induced $A$-action. This generalizes \cite{CHLLRXS26}*{Definition~5.1}, which treats the case where $A$ is a cyclic group. As such, we are in the setting of \cite{CHLLRXS26}*{Remark~5.2}, and we take
\[
{}^L G \ceq {}^LG^\circ \rtimes A, 
\]
and thus Langlands parameters for $G(F)$, in this setting, are $A$-conjugacy classes of Langlands parameters for $G^\circ(F)$, as in \cite{Kal22}*{Section~4.6}. That is, 
$$\Phi(G,F) = \Phi(G^\circ, F)/A.$$ From \cite{CHLLRXS26}*{Definition~5.3}, an infinitesimal parameter is, as in the connected case, a Langlands parameter trivial on $\SL_2(\CC)$, and the Vogan variety, as always, the $\dualgroup{G}$-variety $X_\lambda$, is defined in the same fashion as in the connected case \cite{CHLLRXS26}*{Section~10}. Furthermore, although it is not the case, in general, that $X_\lambda$ is a Vogan variety for $\dualgroup{G}^\circ$, it is straightforward to check that the proof of Theorem~\ref{thm:connectedDecomposition} requires no additional structure on the variety. As such, we may apply the same argument in the context of $\dualgroup{G}^\circ$ acting on $X_\lambda$ under the restricted action, and we get a comparable decomposition
\[
\Perv_{\dualgroup{G}^\circ}(X_\lambda) \simeq \bigoplus_{\delta \in H^1(F,G^\circ) }\Perv_{\dualgroup{G}^\circ}(X_\lambda)^{\delta}, 
\]
where $\Perv_{\dualgroup{G}^\circ}(X_\lambda)^{\delta}$ is defined, analogously, as the full subcategory of $\Perv_{\dualgroup{G}^\circ}(X_\lambda)$ whose simple constituents satisfy the same condition stated in Proposition~\ref{prop:Pullback}, upon pullback to $\dualgroup{G}^\circ/Z(\dualgroup{G}^\circ)^{\Gamma_F} \times X_\lambda$ along the action map. 

Now, following \cite{CHLLRXS26}*{Definition~3.5}, we consider the pure inner forms of $G$ arising from cocycles in $Z^1(F,G^\circ)$. By \cite{Ser97}*{Chapter~I, Proposition~39}, the corresponding classes in $H^1(F,G)$ are naturally indexed by the $A$-orbits of $H^1(F,G^\circ)$. Accordingly, we will refer to an $A$-orbit $[\delta] \in H^1(F,G^\circ)/A$ as a \emph{pure inner form} of $G$. 
\begin{lemma}\label{lem:KottwitzEquivariance}
    The Kottwitz isomorphism described in Equation~\ref{eqn:connectedKottwitz} is $A$-equivariant, and, as such, passing to $A$-orbits induces an isomorphism
    \[
\overline{\kappa}: H^1(F,G^\circ)/A \xrightarrow{\sim} \Hom(\pi_0(Z(\dualgroup{G}^\circ)^{\Gamma_F}) , \CC^*)/A
    \]
\end{lemma}
\begin{proof}
The proof of this result follows \emph{mutatis mutandis} from the case of cyclic groups given in \cite{CHLLRXS26}*{Lemma~5.6}, given the functoriality of $\kappa$ with respect to automorphisms of $G^\circ$ \cite{Kot86}*{Theorem~1.2}.
\end{proof}
As in Section~\ref{sec:connected}, our strategy for the decomposition of $\Perv_{\dualgroup{G}}(X_\lambda)$ will once again be to decompose the category according to characters of $\pi_0(Z(\dualgroup{G}^\circ)^{\Gamma_F})$, with the substantive difference that we now consider $A$-orbits of such characters in the setting of disconnected $G$. Since $Z(\dualgroup{G}^\circ)^{\Gamma_F}$ acts trivially on the Vogan variety $X_\lambda$, let 
\[
\alpha:\dualgroup{G}^\circ/Z(\dualgroup{G}^\circ)^{\Gamma_F}\times X_\lambda \to X_\lambda
\]
be the same induced action on the quotient, originally defined in Section~\ref{sec:connected}. For any $a \in A$, define 
\[
\alpha_a: X_\lambda \xrightarrow{\sim} X_\lambda 
\]
to be the automorphism of the Vogan variety induced by the action of $1\rtimes a \in \dualgroup{G}$. 
\begin{lemma}
    Let $\mathcal{F} \in \Perv_{\dualgroup{G}^\circ}(X_\lambda)$ be an equivariant perverse sheaf attached to a pure inner form $\delta \in H^1(F,G^\circ)$. Then, $\alpha_a^* \mathcal{F}$ is attached to the pure inner form $a^{-1} \delta a \in H^1(F,G^\circ)$. 
\end{lemma}
\begin{proof}
    Since $\alpha_a^*$ is an exact autoequivalence, it suffices to establish the desired result for each simple object in the category. By Proposition~\ref{prop:Pullback}, the perverse sheaf $\mathcal{F}$ is attached to $\delta \in H^1(F,G^\circ)$ if and only if 
    \[
\alpha^* \mathcal{F} \cong \mathcal{L}_{\kappa(\delta)} \boxtimes \mathcal{F} , 
    \]
using the notation from the same proposition, where $\alpha$ denotes the induced action on the quotient defined above and $\kappa$ is the Kottwitz isomorphism for $G^\circ$. Let $\tilde{c}_a$ denote the action of $a\in A$ on $\dualgroup{G}^\circ$, and let $c_a : \dualgroup{G}^\circ /Z(\dualgroup{G}^\circ)^{\Gamma_F} \xrightarrow{\sim} \dualgroup{G}^\circ /Z(\dualgroup{G}^\circ)^{\Gamma_F} $ denote the automorphism induced by the action of $a\in A$, inherited from the structure of the semidirect product $G = G^\circ \rtimes A$. Then, by the equivariance of the maps involved, it is straightforward to check that
\[
\alpha_a \circ \alpha = \alpha \circ (c_a \times \alpha_a) . 
\]
Moreover, since $\kappa$ is $A$-equivariant by Lemma~\ref{lem:KottwitzEquivariance}, we have, for any $[z] \in \pi_0(Z(\dualgroup{G}^\circ)^{\Gamma_F})$, 
\[
\kappa(a^{-1} \delta a)([z]) = \kappa(\delta)([\tilde{c}_a(z)]).
\]
The local system $\mathcal{L}_{\kappa(\delta)}$ on $\dualgroup{G}^\circ /Z(\dualgroup{G}^\circ)^{\Gamma_F}$ is associated to the character 
\[
\pi_1(\dualgroup{G}^\circ /Z(\dualgroup{G}^\circ)^{\Gamma_F}) \xrightarrow{\partial} \pi_0(Z(\dualgroup{G}^\circ)^{\Gamma_F}) \xrightarrow{\kappa(\delta)} \CC^\times, 
\]
where $\partial$ is the connecting homomorphism in the usual homotopy sequence arising from the exact sequence of algebraic groups
\[
1 \to Z(\dualgroup{G}^\circ)^{\Gamma_F} \to \dualgroup{G}^\circ \to \dualgroup{G}^\circ/Z(\dualgroup{G}^\circ)^{\Gamma_F} \to 1. 
\]
By the naturality of this map, the following diagram commutes: 
\[
\begin{tikzcd}[column sep=large, row sep=large]
    \pi_1(\widehat G^\circ/Z(\dualgroup{G}^\circ)^{\Gamma_F})
        \arrow[r, "\partial"]
        \arrow[d, "\pi_1(c_a)"']
    & \pi_0(Z(\dualgroup{G}^\circ)^{\Gamma_F})
        \arrow[d, "\pi_0(\tilde{c}_a|_{Z(\dualgroup{G}^\circ)^{\Gamma_F}})"] \\
    \pi_1(\widehat G^\circ/Z(\dualgroup{G}^\circ)^{\Gamma_F})
        \arrow[r, "\partial"']
    & \pi_0(Z(\dualgroup{G}^\circ)^{\Gamma_F})
\end{tikzcd}
\]
where $\tilde{c}_a|_{Z(\dualgroup{G}^\circ)^{\Gamma_F}}$ is the restriction. It follows that ${c}_a^* \mathcal{L}_{\kappa(\delta)}$ is associated with the monodromy representation 
\[
\kappa(\delta) \circ \partial \circ \pi_1(c_a) = \kappa(\delta) \circ \pi_0(\tilde{c}_a|_{Z(\dualgroup{G}^\circ)^{\Gamma_F}}) \circ \partial = \kappa(a^{-1} \delta a) \circ \partial, 
\]
which is to say that $c_a^* \mathcal{L}_{\kappa(\delta)} \cong \mathcal{L}_{\kappa(a^{-1} \delta a)}.$ Applying this identification to the pullback $\alpha_a^*\mathcal{F}$, we may calculate
\[
\begin{aligned}
\alpha^*\alpha_a^*\mathcal F
&\cong(c_a\times\alpha_a)^*\alpha^*\mathcal F\\
&\cong(c_a\times\alpha_a)^*
  (\mathcal L_{\kappa(\delta)}\boxtimes\mathcal F)\\
&\cong c_a^*\mathcal L_{\kappa(\delta)}
  \boxtimes\alpha_a^*\mathcal F\\
&\cong\mathcal L_{\kappa(a^{-1}\delta a)}
  \boxtimes\alpha_a^*\mathcal F. 
\end{aligned}
\]
Given the geometric characterization of pure inner forms provided by Proposition~\ref{prop:Pullback}, $\alpha_a^*\mathcal{F}$ is a $\dualgroup{G}^\circ$-equivariant perverse sheaf attached to the pure inner form $a^{-1}\delta a \in H^1(F,G^\circ)$.
\end{proof}
The preceding lemma demonstrates that the action of $A$ on $X_\lambda$ induces an action on $\Perv_{\dualgroup{G}^\circ}(X_\lambda)$ that permutes the summand subcategories indexed by $H^1(F,G^\circ)$. Importantly, while any such summand might not be preserved by the $A$-action, collecting the summands whose indices lie in a common $A$-orbit of $H^1(F,G^\circ)$ produces subcategories that are stable under this induced action on the category. We may then exploit the notion of equivariantization developed in Appendix~\ref{appendix:equivariantization} to obtain a decomposition of the category $\Perv_{\dualgroup{G}}(X_\lambda)$. 

Towards this end, for each such $A$-orbit $[\delta] \in H^1(F,G^\circ)/A$, define $\Perv_{\dualgroup{G}}(X_\lambda)^{[\delta]}$ to be the full subcategory of $\Perv_{\dualgroup{G}}(X_\lambda)$ whose constituent simple objects $\mathcal{F}$ satisfy a decomposition 
\[
\For_{\dualgroup{G}^\circ}^{\dualgroup{G}}(\mathcal{F}) \cong \bigoplus_{\delta' \in [\delta]} \mathcal{F}_{\delta'}, 
\]
upon forgetting to the action of the connected group $\dualgroup{G}^\circ$, where each $\mathcal{F}_{\delta'}$ is an object in the summand subcategory $\Perv_{\dualgroup{G}^\circ}(X_\lambda)^{\delta'}$. 
\begin{theorem}\label{thm:disconnectedDecomposition}
In the case that $G = G^\circ \rtimes A$ for a finite group $A$, there is a decomposition of Abelian categories 
\[
\Perv_{\dualgroup{G}}(X_\lambda) \simeq \bigoplus_{[\delta] \in H^1(F,G^\circ)/A} \Perv_{\dualgroup{G}}(X_\lambda)^{[\delta]}
\]
for any infinitesimal parameter $\lambda:W_F \to {}^L G$, where $[\delta]$ denotes the $A$-orbit of the pure inner form $\delta$ in the orbit set $H^1(F,G^\circ)/A$. 
\end{theorem}
\begin{proof}
    By \cite{Vil94}*{Theorem~4.3,\ Remark~2}, $\Perv_{\dualgroup{G}}(X_\lambda)$ is equivalent to a category of finite dimensional (right) modules over a finite dimensional algebra. In particular, there exists a projective generator $\mathcal{P}$ in $\Perv_{\dualgroup{G}}(X_\lambda)$ and an equivalence of categories
    \[
\Hom_{\Perv_{\dualgroup{G}}(X_\lambda)}(\mathcal{P}, -): \Perv_{\dualgroup{G}}(X_\lambda) \xlongrightarrow{\sim} \Mod(\End_{\Perv_{\dualgroup{G}}(X_\lambda)}(\mathcal{P})). 
    \]
By Theorem~\ref{thm:connectedDecomposition}, forgetting to $\Perv_{\dualgroup{G}^\circ}(X_\lambda)$ gives a decomposition 
\begin{equation}\label{eqn:forget}
\For_{\dualgroup{G}^\circ}^{\dualgroup{G}}(\mathcal{P}) \cong \bigoplus_{\delta \in H^1(F,G^\circ)} \mathcal{P}_\delta
\end{equation}
Apply Corollary~\ref{cor:lastOne} to the morphisms between a pair of perverse sheaves $\mathcal{F}$ and $\mathcal{G}$ in $\Perv_{\dualgroup{G}}(X_\lambda)$ to obtain the natural isomorphism of vector spaces
\[
\Hom_{\Perv_{\dualgroup{G}}(X_\lambda)}(\mathcal{F}, \mathcal{G}) \cong \Hom_{\Perv_{\dualgroup{G}^\circ}(X_\lambda)}(\For_{\dualgroup{G}^\circ}^{\dualgroup{G}}(\mathcal{F}), \For_{\dualgroup{G}^\circ}^{\dualgroup{G}}(\mathcal{G}))^A.
\]
Given this characterization of morphisms in $\Perv_{\dualgroup{G}}(X_\lambda)$, we perform the following calculation:
\[
\begin{aligned}
    \End_{\Perv_{\dualgroup{G}}(X_\lambda)}(\mathcal{P}) & = 
    \Hom_{\Perv_{\dualgroup{G}}(X_\lambda)}(\mathcal{P}, \mathcal{P}) \\
    & \cong \Hom_{\Perv_{\dualgroup{G}^\circ}(X_\lambda)}\left(\For_{\dualgroup{G}^\circ}^{\dualgroup{G}}(\mathcal{P}), \For_{\dualgroup{G}^\circ}^{\dualgroup{G}}(\mathcal{P}) \right)^A\\
    & = \Hom_{\Perv_{\dualgroup{G}^\circ}(X_\lambda)}\left(\bigoplus_{\delta \in H^1(F,G^\circ)} \mathcal{P}_\delta, \bigoplus_{\delta \in H^1(F,G^\circ)} \mathcal{P}_\delta\right)^A  \\
    & \cong \left( \bigoplus_{\delta \in H^1(F,G^\circ)} \Hom_{\Perv_{\dualgroup{G}^\circ}(X_\lambda)}(\mathcal{P}_\delta, \mathcal{P}_\delta) \right)^A \\
    & \cong \bigoplus_{[\delta] \in H^1(F,G^\circ)/A} \left( \bigoplus_{\delta' \in [\delta]} \Hom_{\Perv_{\dualgroup{G}^\circ}(X_\lambda)}(\mathcal{P}_{\delta'}, \mathcal{P}_{\delta'}) \right)^A 
\end{aligned}
\]
Notice that the underlying perverse sheaf $\For(\mathcal{P}_{[\delta]}) = \bigoplus_{\delta' \in [\delta]} \mathcal{P}_{\delta'}$ is $\dualgroup{G}$-equivariant, and $A$-equivariant in particular. Applying Corollary~\ref{cor:lastOne} again to the above calculation then implies that
\[
\left(\bigoplus_{\delta'\in[\delta]}\Hom_{\Perv_{\dualgroup{G}^\circ}(X_\lambda)}\left(\mathcal{P}_{\delta'}, \mathcal{P}_{\delta'}\right)\right)^A \cong \Hom_{\Perv_{\dualgroup{G}}(X_\lambda)}\left(\mathcal{P}_{[\delta]} , \mathcal{P}_{[\delta]}\right).
\]
Given the orthogonality of the summands in the above calculation, we are left with a decomposition of the finite dimensional algebra, 
\[
\End_{\Perv_{\dualgroup{G}}(X_\lambda)}(\mathcal{P}) \cong \bigoplus_{[\delta] \in H^1(F, G^\circ)/A} \End_{\Perv_{\dualgroup{G}}(X_\lambda)}(\mathcal{P}_{[\delta]}),
\]
where the orthogonality of the decomposition ensures that this is an isomorphism of algebras. The requisite categorical decomposition is then a direct corollary of this decomposition of algebras. 
\end{proof}

\begin{corollary}
Let $\phi \in \Phi_\lambda(G,F)$ be any Langlands parameter, with corresponding $\dualgroup{G}$-orbit $C_\phi \subset X_\lambda$. Let $\mathcal{F}=\IC(\mathcal{M})$ be a simple $\dualgroup{G}$-equivariant perverse sheaf, so that the defining $\dualgroup{G}$-equivariant local system $\mathcal{M}$ lives on $C_\phi$ and has monodromy representation
\[
\mu:\pi_0(Z_{\dualgroup{G}}(x_\phi)) \to \GL(\mathcal{M}_{x_\phi}), 
\]
for some choice of basepoint $x_\phi \in C_\phi$. Then $\mathcal{F}$ belongs to the
summand indexed by $[\delta]$ if and only if
$\kappa(\delta')$, for some $\delta'\in[\delta]$,
appears as an irreducible constituent of the
restriction of $\mu$ along
\[
    \pi_0(Z(\dualgroup{G}^\circ)^{\Gamma_F})\longrightarrow
    \pi_0(Z_{\dualgroup{G}}(x_\phi)).
\]
Moreover, this characterization is equivalent to the existence of an isomorphism 
\[
\alpha^*\For_{\dualgroup{G}^\circ}^{\dualgroup{G}}(\mathcal{F} )\cong \bigoplus_{\delta' \in [\delta]} \mathcal{L}_{\kappa(\delta')} \boxtimes \mathcal{F}_{\delta'}; \qquad \For_{\dualgroup{G}^\circ}^{\dualgroup{G}}(\mathcal{F} ) \cong \bigoplus_{\delta' \in [\delta]} \mathcal{F}_{\delta'}, 
\]
where, here, $\alpha:\dualgroup{G}^\circ/Z(\dualgroup{G}^\circ)^{\Gamma_F} \times X_\lambda \to X_\lambda$ is taken to be action induced by the $\dualgroup{G}^\circ$-action on the quotient, and the $\mathcal{L}_{\kappa(\delta)}$ are the same local systems on $\dualgroup{G}^\circ/Z(\dualgroup{G}^\circ)^{\Gamma_F}$ corresponding to pure inner forms $\delta \in H^1(F,G^\circ)$ from Section~\ref{sec:connected}. 
\end{corollary}
\begin{proof}
The desired result is an immediate corollary of the geometric characterization of simple $\dualgroup{G}^\circ$-equivariant perverse sheaves attached to pure inner forms
in Section~\ref{sec:connected} and the definition of the summand subcategory $\Perv_{\dualgroup{G}}(X_\lambda)^{[\delta]}$. 
\end{proof}
In particular, the decomposition of the category of $\dualgroup{G}$-equivariant perverse sheaves on the Vogan variety $X_\lambda$ according to pure inner forms $[\delta] \in H^1(F,G^\circ)/A$ obtained in Theorem~\ref{thm:disconnectedDecomposition} recovers the partition of enhanced Langlands parameters according to pure inner forms established in \cite{CHLLRXS26}*{Proposition~5.7}, while establishing a geometric characterization of pure inner forms in the disconnected setting.

\appendix

\section{Equivariantization of Perverse Sheaves}\label{appendix:equivariantization}

Equivariantization of additive categories is a standard construction in a much more general context, for additive categories and beyond (\emph{cf.}, \cite{BO23}, \cite{Sun19}), though we could not find an explicit treatment for its construction specifically in the context of perverse sheaves on a variety that are equivariant with respect to a disconnected algebraic group. As such, in this appendix, we demonstrate equivariantization in this specific context explicitly. 

Let $G = G^\circ \rtimes A$ be an algebraic group acting on an algebraic variety $X$, where $A$ is a finite group and $G^\circ$ denotes its identity component. Given $\Perv_{G^\circ}(X)$, the category of $G^\circ$-equivariant perverse sheaves on $X$ given by the restricted $G$-action, let $\Perv_{G^\circ}(X)^A$ denote the \emph{category of $A$-equivariant objects} in $\Perv_{G^\circ}(X)$, defined on objects to be triples $(\mathcal{F}, \varepsilon^\circ, (\tau_a)_{a\in A})$, where $\mathcal{F}$ is a $G^\circ$-equivariant perverse sheaf on $X$, with
\[
\varepsilon^\circ: (\alpha^\circ)^* \mathcal{F} \xrightarrow{\sim} (p^\circ)^* \mathcal{F} 
\]
the isomorphism defining the equivariance according to $\alpha^\circ, p^\circ : G^\circ \times X \to X$ being the restricted $G$-action and projection maps, respectively, and 
\[
\tau_a: \alpha(a,-)^*\mathcal{F} \xrightarrow{\sim} \mathcal{F} ; \quad \tau_{ab} = \tau_b \circ \alpha(b,-)^*\tau_a, \quad \tau_1 = \id_\mathcal{F}
\]
a collection of isomorphisms in $\Perv_{{G}^\circ}(X)$, called \emph{transfer isomorphisms}, where $\alpha(a,-)$ denotes the algebraic automorphism of $X$ induced by the action at $a$, for every $a \in A$. Clearly, the condition on the $\tau_a$ is simply the cocycle condition from \cite{Achar}*{Definition~6.2.3}. If there is no risk of confusion, we will abbreviate the notation of such a triple to the notation for its underlying perverse sheaf, that is, we write $\mathcal{F} = (\mathcal{F}, \varepsilon^\circ, (\tau_a)_{a\in A})$. Morphisms in $\Perv_{G^\circ}(X)^A$ are morphisms in $\Perv_{G^\circ}(X)$ that are compatible with the transfer maps, \emph{i.e.}, $G^\circ$-equivariant morphisms $f: \mathcal{F} \to \mathcal{G}$ satisfying
\[
f \circ \tau_a = \upsilon_a \circ \alpha(a, -)^*f,
\]
where $\tau_a$ and $\upsilon_a$ denote the transfer isomorphisms at $a \in A$, for $\mathcal{F}$ and $\mathcal{G}$, respectively. 
\begin{lemma}\label{lem:homLemma}
    Let $\mathcal{F} = (\mathcal{F}, \varepsilon^\circ, (\tau_a)_{a\in A})$ and $\mathcal{G} = (\mathcal{G}, \eta^\circ, (\upsilon_a)_{a\in A})$ define a pair of objects in $\Perv_{G^\circ}(X)^A$. Then, there is a natural isomorphism of vector spaces
    \[
\Hom_{\Perv_{G^\circ}(X)^A}(\mathcal{F}, \mathcal{G}) \cong \Hom_{\Perv_{G^\circ}(X)}(\mathcal{F}, \mathcal{G})^A 
    \]
where the latter denotes the fixed points of $\Hom_{\Perv_{G^\circ}(X)}(\mathcal{F}, \mathcal{G})$ according to the right $A$-action
\[
f\cdot a = \upsilon_a \circ \alpha(a,-)^*f \circ \tau_a^{-1}.
\]
\end{lemma}
\begin{proof}
    Given the cocycle condition for the transfer isomorphisms, we have, for any $a, b\in A$, 
   \[
\begin{aligned}
(f\cdot a)\cdot b
&=\upsilon_b\circ b^*
(\upsilon_a\circ a^*f\circ\tau_a^{-1})
\circ\tau_b^{-1}\\
&=\upsilon_{ab}\circ(ab)^*f\circ\tau_{ab}^{-1}\\
&=f\cdot(ab). 
\end{aligned}
\]
This verifies that this is indeed an $A$-action, given that $f\cdot 1_A = f$ as we have assumed both transfer maps at the identity in $A$ give the identity on the corresponding perverse sheaf. Now, by definition, $f \in \Hom_{\Perv_{G^\circ}(X)}(\mathcal{F},\mathcal{G})$ is a morphism in the $A$-equivariantization of the category if and only if $f\circ \tau_a = \upsilon_a \circ \alpha(a,-)^* f$, for every $a \in A$. Equivalently, 
\[
f = \upsilon_a \circ \alpha(a, -)^*f \circ \tau_a^{-1} = f\cdot a,
\]
and the result follows. 
\end{proof}

\begin{proposition}\label{prop:equivEquivalence}
Let $G = G^\circ \rtimes A$ be a complex algebraic group acting on an algebraic variety $X$, where $A$ is finite. The forgetful functor $\For_{G^\circ}^G:\Perv_G(X) \to \Perv_{G^\circ}(X)$ lifts to an equivalence of categories
    \[
\widetilde{\For}_{G^\circ}^G: \Perv_G(X) \xrightarrow{\sim} \Perv_{G^\circ}(X)^A, 
    \]
where a $G$-equivariant perverse sheaf $(\mathcal{F}, \varepsilon)$ gets sent to the triple $(\mathcal{F}, \varepsilon^\circ , (i_a^* \varepsilon)_{a\in A})$, where $i_a:X \to G \times X$ denotes the embedding $x \mapsto (a,x)$, and $\widetilde{\For}_{G^\circ}^G$ is the identity on morphisms.
\end{proposition}
\begin{proof}
    Let $\alpha, p:G \times X \to X$ denote the action and projection morphisms, respectively, and let $\alpha^\circ, p^\circ$ denote their respective restrictions along $(i \times \id_X):G^\circ\times X \hookrightarrow G \times X$. For any $G$-equivariant perverse sheaf $(\mathcal{F}, \varepsilon)$, set
    \[
\widetilde{\For}_{G^\circ}^G(\mathcal{F}, \varepsilon) = (\mathcal{F}, \varepsilon^\circ, (\tau_a)_{a\in A}),
    \]
with the notation $\varepsilon^\circ \ceq (i \times \id_X)^* \varepsilon$ and $\tau_a = i_a^*\varepsilon$ for every $a\in A$. The cocycle condition for $G$-equivariant perverse sheaves ensures that each $\tau_a$ is $G^\circ$-equivariant and satisfies
\[
\tau_{ab} = \tau_b \circ \alpha(b,-)^* \tau_a.
\]
If $f:(\mathcal{F}, \varepsilon) \to (\mathcal{G}, \upsilon)$ is a morphism of $G$-equivariant perverse sheaves, then the identity
\[
f \circ i_a^* \varepsilon
= i_a^*\upsilon \circ \alpha(a,-)^* f,
\]
is an immediate consequence of the $G$-equivariance of the morphism, since it must be $A$-equivariant in particular. Thus, $\widetilde{\For}_{G^\circ}^G$ is indeed a functor valued in $\Perv_{G^\circ}(X)^A$. Moreover, since $G$ is generated by both $G^\circ$ and $A$, a morphism between two perverse sheaves in $\Perv_{G}(X)$ is $G$-equivariant if and only if it is $G^\circ$-equivariant and compatible with the transfer isomorphisms attached to $A$, as those transfer maps satisfy the cocycle condition for elements in $A$, by construction. It follows that $\widetilde{\For}_{{G}^\circ}^{G}$ is fully faithful and it remains to show that this functor is essentially surjective. 

Given an object $\mathcal{F} = (\mathcal{F}, \varepsilon^\circ , (\tau_a)_{a\in A})$ in $\Perv_{G^\circ}(X)^A$, for every $a \in A$, define the morphisms of algebraic varieties
\begin{align*}
    s_a & :  G^\circ \times X \to G\times X ; &&(g,x) \mapsto (ga, x) \\
    t_a& : G^\circ \times X \to G^\circ \times X; \qquad && (g,x)\mapsto (g,\alpha(a,x)). 
\end{align*}
It is easy to see that $\alpha \circ s_a = \alpha^\circ \circ t_a$. Given the usual decomposition $G \times X\cong \bigsqcup_{a\in A} G^\circ a \times X$, for every $ a\in A$, define the isomorphism 
\[
\varepsilon_a \ceq (p^\circ)^* \tau_a \circ t_a^* \varepsilon^\circ. 
\]
This defines an isomorphism on each disconnected piece $G^\circ a \times X$, and the universal property for coproducts ensures that these morphisms may be glued together uniquely to obtain an isomorphism $\varepsilon : \alpha^*\mathcal{F} \to p^* \mathcal{F}$, that is, so that
\[
s_a^* \varepsilon = \varepsilon_a ,
\]
for each $a \in A$. Taken together, the cocycle conditions for $\varepsilon^\circ$ and $\tau_a$, for each $a\in A$, ensure that $\varepsilon$ satisfies the cocycle condition for multiplication in $G$. Moreover, $G^\circ$-equivariance follows by assumption. We conclude that $(\mathcal{F}, \varepsilon)$ is an object in $\Perv_G(X)$ and 
\[
\widetilde{\For}_{G^\circ}^G (\mathcal{F}, \varepsilon) \cong (\mathcal{F}, \varepsilon^\circ, (\tau_a)_{a\in A}),
\]
is implied, by construction. The functor $\widetilde{\For}_{G^\circ}^G$ is, therefore, essentially surjective. 
\end{proof}
\begin{corollary}\label{cor:lastOne}
Take $\mathcal{F}$ and $\mathcal{G}$ to be any pair of $G$-equivariant perverse sheaves on $X$. Then, there is a natural isomorphism 
\[
    \Hom_{\Perv_G(X)}(\mathcal F,\mathcal G)
    \cong
    \Hom_{\Perv_{G^\circ}(X)}
    \bigl(
        \For_{G^\circ}^G(\mathcal F),
        \For_{G^\circ}^G(\mathcal G)
    \bigr)^A.
\]
\end{corollary}
\begin{proof}
The result is an immediate consequence of the combination of Lemma~\ref{lem:homLemma} and Proposition~\ref{prop:equivEquivalence}.
\end{proof}

\pagebreak

\noindent
\textbf{Acknowledgements.} The author gratefully acknowledges financial support
from the National Research Council Canada (NRC)
through the project \emph{Adelic Quantum Computing}
(Agreement No.~1041230). The author also thanks
Clifton Cunningham, Aninda Sinha, and Quantum Horizons Alberta for their
support of this research.

\noindent
\textbf{AI Disclosure.} OpenAI's generative language model ChatGPT 6.2 (Sol) was used in the preparation of this manuscript to assist with copyediting, literature
review, and the analysis and refinement of mathematical arguments, all of which the author has independently verified. The author takes full responsibility for
the contents of the paper.

\bibliographystyle{plain}
\bibliography{references}

\end{document}